\documentclass{article}

\usepackage{arxiv}
\usepackage{tikz}

\usepackage[utf8]{inputenc} 
\usepackage[T1]{fontenc}    
\usepackage{hyperref}       
\usepackage{url}            
\usepackage{booktabs}       
\usepackage{amsfonts}       
\usepackage{nicefrac}       
\usepackage{microtype}      
\usepackage{graphicx}
\usepackage{amsmath}
\usepackage{amsthm}
\usepackage{amssymb}

\usepackage{algorithm}
\usepackage{algpseudocode}
\usepackage{environ}
\usepackage[section]{placeins} 
\usepackage[most]{tcolorbox}

\newtheorem{thm}{Theorem}[section]
\newtheorem{lem}[thm]{Lemma}
\newtheorem{prop}[thm]{Proposition}
\newtheorem{cor}[thm]{Corollary}
\newtheorem{conj}[thm]{Conjecture}
\newtheorem{defn}[thm]{Definition}
\newtheorem{exmp}{Example}[section]
\newtheorem{rem}{Remark}

\title{On termination of digit-sum quotient sequences for varying $a_0$ and base $b$}

\author{
  Benjamin Peet, Melanie Pe\~na, Ian Rivera, Sean Rivera, Nolan Wegeleben\\
  Department of Mathematics\\
  St. Martin's University\\
  Lacey, WA 98503 \\
  \texttt{bpeet@stmartin.edu} \\
}

\begin{document}
\maketitle

\begin{abstract}
We study sequences of natural numbers with $a_n = a_{n+1}/\sigma_b(a_{n+1})$ and $a_{n+1} \neq a_n$, where $\sigma_b$ is the sum of digits in base $b$; each term after the first is therefore a Harshad (or Niven) number. We ask, for a starting value $a_0$ and base $b$, whether every such sequence must terminate. We show that if $\sigma_b(a_0)$ is a positive power of $b$ there is an infinite sequence obtained by repeatedly multiplying by that power. We also construct periodic sequences of a different kind, in which the digit sums alternate, in bases $6$ and $10$, and show that in base $10$ such a sequence with digit sums $6400$ and $15625$ requires a starting value with at least $1732$ digits. When $b-1$ is a prime power, we show that the terms of any sequence are eventually all congruent to $0$ or all to $1$ modulo $b-1$. By computation, we prove that every sequence starting at $a_0 = 1$ terminates in bases $2, 3, 4, 5, 6, 8, 9, 10, 12, 14$ and $18$. Finally, we give a heuristic argument, based on a critical branching process and supported by a Monte Carlo test, for the conjecture that every sequence starting at $a_0 = 1$ terminates in every base.
\end{abstract}


\section{Introduction}

The sum of digits function $\sigma_b$ sums the base $b$ digits of natural number. 

We investigate the question of whether there exists an infinite sequence of natural numbers $(a_n)$ such that:
$$a_n=\frac{a_{n+1}}{\sigma_b(a_{n+1})}$$

for given values of $a_0$ and base $b$ and where $a_{n+1}\neq a_n$, equivalently $\sigma_b(a_{n+1})\geq2$.

Each term $a_{n+1}$ is a Harshad (or Niven) number, that is, a number divisible by its own digit sum, whose quotient is again the previous term. In base $10$ with $a_0=1$ the possible terms are listed in the OEIS as sequence A114440~\cite{oeisA114440}, which is known to be finite with $15{,}095$ terms. This was brought to the attention of the reader by the work of \cite{bloem2005harshad} about multiple Harshad numbers. In a sequence as above each number is a multiple Harshad number. 

We give some preliminary results and expository material before presenting our main results.

\section{Definitions}

We consider natural numbers in various bases $b>1$ according to the Basis Representation Theorem \cite{andrews1994number}.  Then, for each positive integer $n$,  there exists a unique representation where $$n=x_sb^s+x_{s-1}b^{s-1}+...+x_0$$ where $x_s\neq0$,  and where each $x_i$ is a nonnegative integer less than $b$. We accordingly define the number of digits function in base $b$ to be $d_b(n)=s+1$ and the sum of digits function in base $b$ to be $\sigma_b(n)=x_0+\ldots+x_s$.

Numbers will be assumed to be presented in base 10, unless given a base subscript. Hence thirteen could be presented as $13=21_6=111_3$.

A residue class modulo a positive integer $b$ is the set of all integers that leave the same remainder when divided by $b$. \cite{andrews1994number}

A Harshad or Niven number in base $b$ is any natural number that is divisible by the sum of its digits \cite{gupta2025exploring}. That is, $\sigma_b(n)\mid n$.

We then define a Harshad sequence in base $b$ to be a sequence in which for each $n$, $a_n=\frac{a_{n+1}}{\sigma_b(a_{n+1})}$ and $a_n\neq a_{n+1}$.

Given an $a_0$ and base $b$, we can consider all possible sequences in the form of a graph. This will be a graph that contains no cycles, that is, a tree \cite{bondy2008graph}. We denote this as $T_b(a_0)$: its vertices are $a_0$ and the terms of all Harshad sequences starting at $a_0$, and two vertices representing numbers $x$ and $y$ with $x\neq y$ are connected by an edge if $x = \frac{y}{\sigma_b(y)}$. Sometimes $y$ is referred to as the child or successor of $x$ and $a_0$ is the root of the tree.

\section{Preliminary results and examples}

\subsection{Examples}
Some examples of Harshad numbers in base 10 are $$18, 21, 27, 108, 3402$$ In base 2, $$ 2, 10, 24, 32, 40$$ In base 3, $$12, 30, 54, 96, 244$$ In base 5, $$10, 75, 128, 264, 882$$

Some Harshad number sequences in base $10$ include {$1, 7, 21, ...$}; {$1, 6, 54, ...$}; {$1, 4, 24, ...$}; {$1, 8, 72, ...$}; {$1, 9, 81, ...$}; {$1, 3, 27... $}; {$1, 2, 18,...$}. We give partially the hand-calculated tree $T_{10}(1)$:

\begin{figure}[ht]
\centering
\includegraphics[height=10cm]{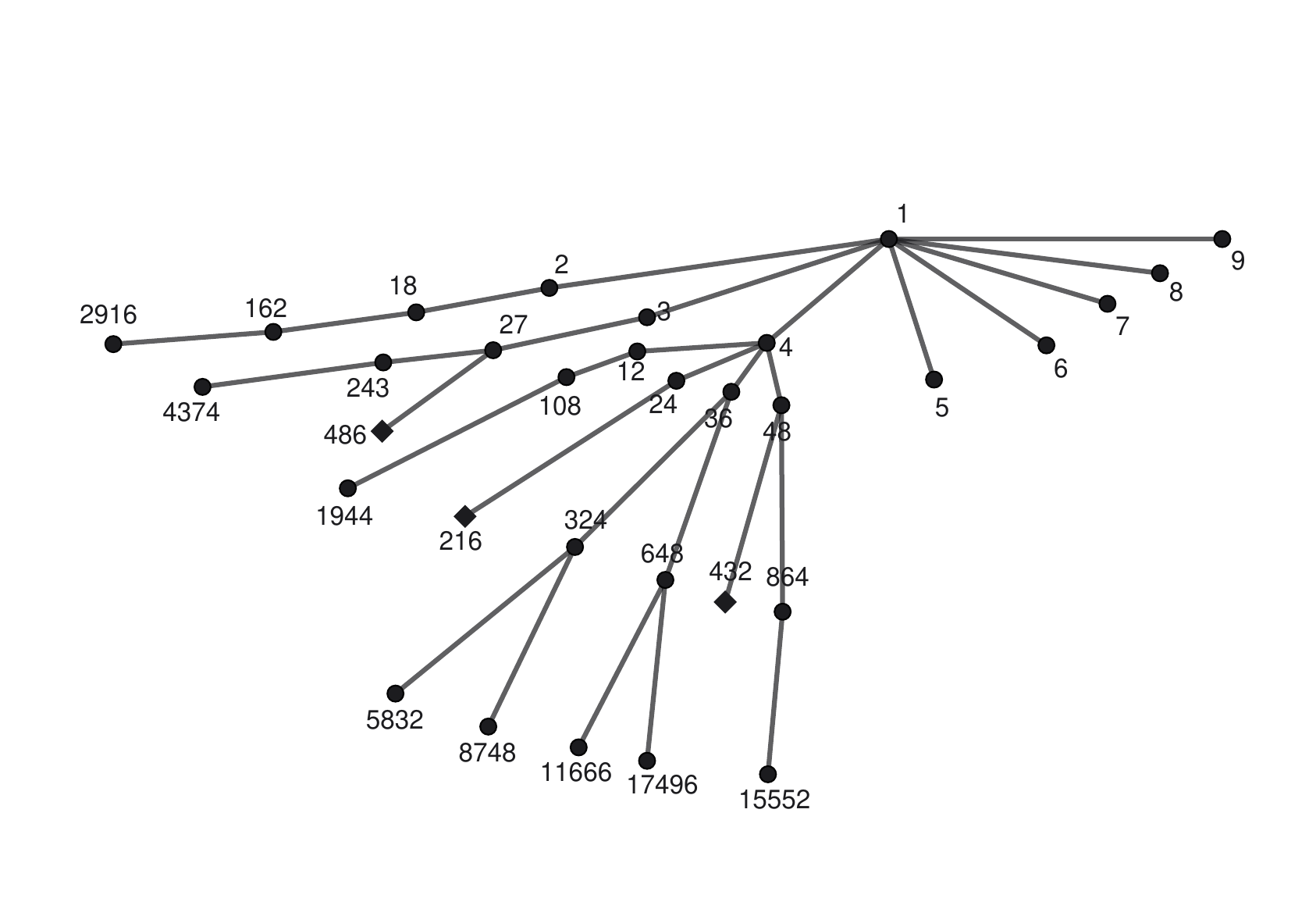}
\caption{Partial tree of $T_{10}(1)$. Here vertices with circles will have children and with squares will not, that is, are leaves of the tree.}
\end{figure}

\subsection{Basic Lemmas}

We give now some elementary lemmas that we use throughout.

\begin{lem}\label{lem:subadd}
For any base $b$ and natural numbers $u,v$,
$\sigma_b(u+v)\leq\sigma_b(u)+\sigma_b(v)$.
\end{lem}

\begin{proof}
We add $u$ and $v$ digit by digit in base $b$ as per elementary school addition problems. If no column carries into the next, the digits of
$u+v$ are the column sums and $\sigma_b(u+v)=\sigma_b(u)+\sigma_b(v)$. Each time a carry is required, the first column loses $b$ and the next column gains $1$. Hence the overall total sum decreases by $b-1$. Hence $\sigma_b(u+v)=\sigma_b(u)+\sigma_b(v)-(b-1)C$, where
$C\geq 0$ is the number of carries.
\end{proof}

\begin{lem}\label{lem:submult}
For any base $b$ and natural numbers $x$ and $y$,
$\sigma_b(xy)\leq\sigma_b(x)\,\sigma_b(y)$.
\end{lem}

\begin{proof}
Write $y=\sum_j y_jb^j$ with base-$b$ digits $y_j$. Then
$xy=\sum_j b^j(y_jx)$, and $y_jx$ is a sum of $y_j$ copies of $x$. By
Lemma~\ref{lem:subadd}, and since appending zeros does not change the digit sum,
$$\sigma_b(xy)\leq\sum_j\sigma_b\big(b^j(y_jx)\big)=\sum_j\sigma_b(y_jx)
\leq\sum_j y_j\,\sigma_b(x)=\sigma_b(x)\,\sigma_b(y).$$
\end{proof}

The next Lemma gives a useful characterization for the existence of a next term $a_{n+1}$:

\begin{lem}
Suppose that we have a Harshad sequence in base $b$ up to a term $a_n$. There exists a term $a_{n+1}$ in the sequence if and only if there exists a solution to $x=\sigma_b(a_nx)$ with $x\geq 2$
\end{lem}

\begin{proof}
    Suppose there is such an $a_{n+1}$. Then $\frac{a_{n+1}}{\sigma_b(a_{n+1})}=a_n$, equivalently $a_{n+1}=a_n\sigma_b(a_{n+1})$.
    This is, if and only if $\sigma_b(a_{n+1})=\sigma_b(a_n\sigma_b(a_{n+1}))$ that is, there is a solution to $x=\sigma_b(a_nx)$.
    Hence $x=\sigma_b(a_{n+1})$ which can be thought of as the multiplier in the sequence.
    Conversely, if $x\geq 2$ and $x=\sigma_b(a_nx)$, then $a_{n+1}=a_nx$ satisfies $\frac{a_{n+1}}{\sigma_b(a_{n+1})}=a_n$ and $a_{n+1}\neq a_n$.
\end{proof}

\begin{lem}\label{lem:finite}
    Given a natural number $a_n$ there are only finitely many possible $y$ such that $\frac{y}{\sigma_b(y)}=a_n$
\end{lem}
\begin{proof}

    We use the characterization from the previous Lemma to define $x$ for a given $a_{n+1}$ by $x=\sigma_b(a_{n+1})$. Thus once again, $x=\sigma_b(a_nx)$.

    Now, $a_nx$ must have at most $d(a_n)+d(x)$ digits. Hence:

    $$x=\sigma_b(a_nx)\leq (b-1)(d(a_n)+d(x))$$

    But also, $x\geq b^{d(x)-1}$, so combining we yield:

    $$b^{d(x)-1}\leq(b-1)(d(a_n)+d(x))$$

    Now, the left hand side is exponential in $d(x)$ whereas the right hand side is only linear. It follows that there exists an $L$ which is the least $l$ such that:

    $$b^{l-1}>(b-1)(d(a_n)+l)$$

    Moreover $l\geq L$ implies $b^{l-1}>(b-1)(d(a_n)+l)$ as there is a single non-negative root to $b^{l-1}=(b-1)(d(a_n)+l)$. Hence every possible $x$ satisfies $d(x)<L$. That is, there are only finitely many possible $x$ and hence finitely many $a_{n+1}=a_nx$.
\end{proof}

Note that we can in fact solve $b^{l-1}=(b-1)(d(a_n)+l)$ for $l$ using the $-1$ branch of the Lambert $W$-function. We could then take $L$ to be the least integer above:

$$-d(a_n)-\frac{1}{\ln(b)} W_{-1}\left( \frac{-\ln(b)}{(b-1)b^{d(a_n)+1}}\right )$$

For more information on the Lambert function see \cite{veberic2010having} and \cite{mezHo2017generalization}.

However, as can be seen in our algorithm and the full code on github, we do not use such a characterization as computationally we need only a whole-number bound. It is much cheaper to simply find such a bound by a short loop.

\begin{prop}
The tree $T_b(a_0)$ is isomorphic to the tree $T_b(ba_0)$.
\end{prop}

\begin{proof}
First note that multiplying a number by $b$ appends a zero to its base-$b$ digits, so $\sigma_b(bx)=\sigma_b(x)$ for every $x$.

Now suppose $\frac{a_{n+1}}{\sigma_b(a_{n+1})}=a_n$ with $a_{n+1}\neq a_n$. Multiplying both
sides by $b$ and using $\sigma_b(ba_{n+1})=\sigma_b(a_{n+1})$ gives
$$\frac{ba_{n+1}}{\sigma_b(ba_{n+1})}=ba_n,$$
with $ba_{n+1}\neq ba_n$. 

Conversely, suppose that $\frac{y}{\sigma_b(y)}=ba_n$, so $b$
divides $y$, and $\sigma_b(y/b)=\sigma_b(y)$. Hence
$$\frac{y/b}{\sigma_b(y/b)}=\frac{y}{b\,\sigma_b(y)}=a_n,$$
and $y/b\neq a_n$. 

Hence there is a one-to-one correspondence between Harshad sequences in base $b$ starting at $a_0$ and Harshad sequences in base $b$ starting at $ba_0$. That is, an isomorphism between $T_b(a_0)$ and $T_b(ba_0)$.

\end{proof}

In order to link the termination of Harshad sequences to the finiteness of the tree $T_b(a_0)$ we first state König's Lemma \cite{konig1927schlussweise}:

\begin{lem}
    An infinite rooted tree in which every vertex has only finitely many children contains an infinite path.
\end{lem}

Hence, by Lemma~\ref{lem:finite} and König's Lemma, we can assert that the statement "any Harshad sequence in base $b$ beginning at $a_0$ terminates" is equivalent to "$T_b(a_0)$ is finite".

We now give a couple of results that will be useful when considering residue classes:

\begin{lem}\label{lem:modN}
For every natural number $x$, $\sigma_b(x)\equiv x \pmod{b-1}$.
\end{lem}

\begin{proof}
Write $x=\sum_{i=0}^{s}x_ib^i$ with digits $x_i\in\{0,1,\ldots,b-1\}$. Then
\begin{align*}
x &= \sum_{i=0}^{s}(b^i-1)x_i+\sum_{i=0}^{s}x_i\\
  &= (b-1)\sum_{i=1}^{s}\big(b^{i-1}+\cdots+b+1\big)x_i+\sigma_b(x),
\end{align*}
Hence
$x\equiv\sigma_b(x)\pmod{b-1}$.
\end{proof}

\begin{cor}\label{cor:modN}
For every term of a Harshad sequence, $\sigma_b(a_n)\equiv a_n \pmod{b-1}$.
\end{cor}

Hence, given $a_n$, $a_{n+1}=\sigma_b(a_{n+1})a_n$, we have $(a_n-1)\sigma_b(a_{n+1})\equiv 0\pmod{b-1}$ so that $\sigma_b(a_{n+1})$ is divisible by $\frac{b-1}{\gcd(a_n-1,b-1)}$. This will allow us to refine the search in our algorithm.

We finally give a remark to gives some sense of how large the numbers grow in such sequences:

\begin{rem}\label{rem:product}
Applying $a_{i+1}=\sigma_b(a_{i+1})\,a_i$ repeatedly gives, for $m\geq n$,
$$a_m=\sigma_b(a_m)\,\sigma_b(a_{m-1})\cdots\sigma_b(a_{n+1})\,a_n .$$
In particular $a_n=a_0\,\sigma_b(a_1)\cdots\sigma_b(a_n)$, and since
$\sigma_b(a_i)\geq 2$ for $i\geq 1$ (as $a_i\neq a_{i-1}$), $a_n\geq 2^na_0$. So the
terms grow at least exponentially, and a term at depth $n$ has at least about
$n\log_b 2$ base-$b$ digits.
\end{rem}

\subsection{base $b=2$}

We briefly address the binary base $b=2$. If $a_0=1$, a child is a number $x\geq 2$
with $\sigma_2(x)=x$. For $x\geq 3$ we have $\sigma_2(x)\leq d_2(x)<x$, and
$\sigma_2(2)=1$, so there is no such $x$. Hence $T_2(1)$ is simply the root $1$.

    \section{Pseudocode}

We give here our pseudocode for finding $T_b(a_0)$..

\begin{algorithm}[ht]
\caption{Finding $T_b(a_0)$}\label{alg:levels}
\begin{algorithmic}[1]
\Require base $b\geq 2$, root $a_0$
\State $\mathit{level}[0]=[a_0]$;\quad $n= 0$
\While{$\mathit{level}[n]$ is nonempty}
  \State $\mathit{next}=[\,]$
  \For{each $m$ in $\mathit{level}[n]$}
    \State  $L=$ least $L\geq 1$ with $b^{L-1}>(b-1)(d(m
    )+L)$ \Comment{$x\le (b-1)(d(m)+L)$, Lemma~\ref{lem:finite}}
    \State $s=(b-1)/\gcd(m-1,b-1)$ \Comment{$s\mid x$, Section~\ref{sec:modN}}
    \For{$x$ a multiple of $s$ with $2\leq x\leq (b-1)(d(m)+L)$}
      \If{$\sigma_b(mx)==x$} \State append $mx$ to $\mathit{next}$ \EndIf
    \EndFor
  \EndFor
  \If{$\mathit{next}$ is empty} \State \Return ``finite, height $n$'' \EndIf
  \State $\mathit{level}[n+1]=\mathit{next}$;\quad $n= n+1$
\EndWhile

\end{algorithmic}
\end{algorithm}

\section{Main Results}
\subsection{Modulo $b-1$}\label{sec:modN}

In our investigations, when working with base $10$ the terms of the sequence very quickly become exclusively multiples of $9$, that is $0$ modulo $b-1$.

In the base $10$ case, the terms become $0$ modulo $9$ and in the following section we see that for $a_0=19$ with $b=10$ the terms of the sequence $19, 190, 1900, \ldots$ remain at $1$ modulo 9.

\begin{thm}\label{thm:primepower}
Let $b-1$ be a prime power. If $a_n\not\equiv1\text{ mod }b-1$, then $a_m\equiv0\text{ mod }b-1$ for all $m\geq n+2$.
\end{thm}
\begin{proof}
   Let $b-1=p^k$ and $a_n\not\equiv 1 \pmod{b-1}$. Note that
$a_{n+1}=\sigma_b(a_{n+1})a_n$, so that as
$a_{n+1}\equiv\sigma_b(a_{n+1}) \pmod{p^k}$ by Corollary~\ref{cor:modN} we have
$a_{n+1}\equiv a_{n+1}a_n \pmod{p^k}$. Hence:
\begin{equation}\label{eq:keyrelation}
a_{n+1}(a_n-1)\equiv 0 \pmod{p^k}
\end{equation}

We consider two cases:

1) $p\nmid a_n-1$.

Hence $a_n-1$ is invertible modulo $p^k$ and by \eqref{eq:keyrelation} we can
divide by $a_n-1$ to yield $a_{n+1}\equiv 0 \pmod{p^k}$, and in particular
$p\mid a_{n+1}$.

2) $p\mid a_n-1$.

Note that $p^k\nmid a_n-1$, so $a_n-1$ has fewer than $k$ factors of $p$. Since
$p^k$ divides the product in \eqref{eq:keyrelation}, we must have $p\mid a_{n+1}$.

Hence in either case $p\mid a_{n+1}$, and thus $p\nmid a_{n+1}-1$, and so
$a_{n+1}-1$ is invertible modulo $p^k$.

Now $a_{n+2}=\sigma_b(a_{n+2})a_{n+1}$, so again by Corollary~\ref{cor:modN} we
have $a_{n+2}\equiv a_{n+2}a_{n+1} \pmod{p^k}$ and
$$a_{n+2}(a_{n+1}-1)\equiv 0 \pmod{p^k}.$$

As $a_{n+1}-1$ is invertible we can divide by it to yield
$a_{n+2}\equiv 0 \pmod{p^k}$.

Finally, every $a_m$ with $m\geq n+2$ is a multiple of $a_{n+2}$, so
$a_m\equiv 0 \pmod{b-1}$ for all $m\geq n+2$.

\end{proof}

As an immediate corollary, we see two paths:

\begin{cor}
    Let $b-1$ be a prime power. Given a Harshad sequence $(a_n)$, either $a_n\equiv 1\text{ mod }b-1$ for all $n$ or $a_n\equiv 0\text{ mod }b-1$ for all $n$ from some point on.
\end{cor}

To initially generalize Theorem~\ref{thm:primepower}, we give:

\begin{cor}\label{cor:primepowerfactor}
Let $q=p^k$ be a prime power dividing $b-1$, and let $(a_n)$ be a Harshad sequence in base $b$.If $a_n\not\equiv 1 \pmod q$, then $a_m\equiv 0 \pmod q$ for all $m\geq n+2$.

\end{cor}

\begin{proof}
By Corollary~\ref{cor:modN}, $a_{n+1}=\sigma_b(a_{n+1})a_n\equiv a_{n+1}a_n
\text{ mod }b-1$ for every $n$, and since $q$ divides $b-1$ the same congruence holdsmodulo $q$. So for every $n$:
$$a_{n+1}(a_n-1)\equiv 0 \pmod{q}.$$

This is the relation \eqref{eq:keyrelation} with $q$ in place of $b-1$. The proof of Theorem~\ref{thm:primepower} uses only this relation and the fact that the modulus is a power of the prime $p$, so the same argument applies. That is, if
$a_n\not\equiv 1 \pmod q$, then the two cases $p\nmid a_n-1$ and $p\mid a_n-1$
both give $p\mid a_{n+1}$. Hence $a_{n+1}-1$ is invertible modulo $q$, and so
$a_{n+2}\equiv 0 \pmod q$.

Finally, every $a_m$ with $m\geq n+2$ is a multiple of $a_{n+2}$, so
$a_m\equiv 0 \pmod q$ for all $m\geq n+2$.
\end{proof}

To fully generalize Theorem~\ref{thm:primepower} we give:

\begin{cor}\label{cor:idempotent}
Let $b\geq 3$, write $b-1=q_1q_2\cdots q_t$ as a product of powers of distinct
primes, and let $(a_n)$ be an infinite Harshad sequence in base $b$. Then there
are an $n_0$ and a residue class $c$ modulo $b-1$ with $c^2\equiv c \pmod{b-1}$
such that $a_n\equiv c \pmod{b-1}$ for all $n\geq n_0$. If $a_0=1$, then
$c\not\equiv 1 \pmod{b-1}$.
\end{cor}

\begin{proof}
Fix $i$. Either $a_n\equiv 1 \pmod{q_i}$ for all $n$, in which case we set
$c_i=1$ and $n_i=0$, or there is a first index $m_i$ with
$a_{m_i}\not\equiv 1 \pmod{q_i}$. In the second case,
Corollary~\ref{cor:primepowerfactor} gives $a_n\equiv 0 \pmod{q_i}$ for all
$n\geq m_i+2$, and we set $c_i=0$ and $n_i=m_i+2$.

Let $n_0=\max_{1\leq i\leq t} n_i$. For $n\geq n_0$ we then have
$a_n\equiv c_i \pmod{q_i}$ for every $i$. By the Chinese remainder theorem \cite{andrews1994number} there
is a unique class $c$ modulo $b-1$ with $c\equiv c_i \pmod{q_i}$ for all $i$,
and $a_n\equiv c \pmod{b-1}$ for all $n\geq n_0$. Since $c_i\in\{0,1\}$, we have
$c_i^2=c_i$ for each $i$, and so $c^2\equiv c \pmod{b-1}$.

Now suppose $a_0=1$. Then $a_1=\sigma_b(a_1)$, so $a_1$ is a single digit with
$2\leq a_1\leq b-1$, and hence $a_1\not\equiv 1 \pmod{b-1}$. If $a_1$ were
congruent to $1$ modulo every $q_i$, it would be congruent to $1$ modulo $b-1$
by the Chinese remainder theorem. So $a_1\not\equiv 1 \pmod{q_i}$ for some $i$,
which gives $c_i=0$ for that $i$, and therefore $c\not\equiv 1 \pmod{b-1}$.
\end{proof}

\subsection{Sufficient conditions for existence of an infinite sequence}

We give the following example and generalize to the given result.

\begin{exmp}
    Take $a_0=19$ with $b=10$. Then we can define the sequence $a_n=19\times 10^n$:

    $$19,190,1900,19000,\ldots$$

Clearly $\sigma_{10}(19\times10^n)=10$ and $a_n=\frac{a_{n+1}}{10}$.

\end{exmp}

We now characterize the Harshad sequences in which some term has digit sum a
power of $b$. Working backwards, we show that if some term has digit sum $b^j$
with $j\geq 1$, then every earlier term also has digit sum $b^j$, and
$a_i=a_0b^{ij}$.

\begin{lem}\label{lem:rescale}
Suppose that $a_0,a_1,\ldots,a_n$ are the first $n+1$ terms of a Harshad
sequence in base $b$, with $\sigma_b(a_n)=b^j$ for some $j\geq 1$. Then
\begin{enumerate}
    \item $\sigma_b(a_i)=b^j$ for $i=0,1,\ldots,n$;
    \item $a_i=a_0b^{ij}$ for $i=0,1,\ldots,n$.
\end{enumerate}
\end{lem}

\begin{proof}
We prove part 1 by induction downwards from $n$ to $0$. The base case
$\sigma_b(a_n)=b^j$ holds by assumption. Suppose that $\sigma_b(a_i)=b^j$ for
some $i\in\{1,\ldots,n\}$. Then
$a_{i-1}=\frac{a_i}{\sigma_b(a_i)}=\frac{a_i}{b^j}$, so $a_i=b^ja_{i-1}$ and
$\sigma_b(b^ja_{i-1})=\sigma_b(a_i)=b^j$. As multiplying by $b^j$ only appends
zeros in base $b$, we get $\sigma_b(a_{i-1})=b^j$.

We prove part 2 by induction upwards from $0$ to $n$. The base case is
$a_0=a_0b^0$. Suppose that $a_i=a_0b^{ij}$ for some $i\in\{0,\ldots,n-1\}$.
Then $a_{i+1}=\sigma_b(a_{i+1})a_i$, which by part 1 and the inductive
hypothesis gives $a_{i+1}=b^j\cdot a_0b^{ij}=a_0b^{(i+1)j}$.
\end{proof}

Conversely, working forwards, every $a_0$ with digit sum $b^j$ starts such a
sequence, and it never ends.

\begin{prop}\label{prop:ray}
If $\sigma_b(a_0)=b^j$ for some $j\geq 1$, then the sequence given by
$a_n=a_0b^{jn}$ is an infinite Harshad sequence.
\end{prop}

\begin{proof}
The sequence is defined for every $n$, so we only need to check that it
satisfies the Harshad condition. Since multiplying by a power of $b$ only
appends zeros in base $b$, for every $n$ we have
$\sigma_b(a_n)=\sigma_b(a_0b^{jn})=\sigma_b(a_0)=b^j$. Hence
$$\frac{a_{n+1}}{\sigma_b(a_{n+1})}=\frac{a_0b^{j(n+1)}}{b^j}=a_0b^{jn}=a_n,$$
and $a_{n+1}=b^ja_n\neq a_n$ since $b^j\geq 2$.
\end{proof}

As a Corollary to these results, we have:

\begin{cor}\label{cor:rays}
Let $(a_n)$ be a Harshad sequence in base $b$ and let $j\geq 1$.
\begin{enumerate}
    \item If some term $a_n$ has digit sum $b^j$, then $\sigma_b(a_0)=b^j$ and
    $a_i=a_0b^{ij}$ for $i=0,1,\ldots,n$.
    \item If $\sigma_b(a_0)=b^j$, then $a_0$ starts the infinite Harshad sequence $a_n=a_0b^{jn}$.
\end{enumerate}
In particular, if $\sigma_b(a_0)$ is not a power of $b$, no term of any Harshad sequence starting at $a_0$ has digit sum a power of $b$ greater than $1$.
\end{cor}

\begin{proof}
Part 1 is Lemma~\ref{lem:rescale}, and part 2 is
Proposition~\ref{prop:ray}. The final statement follows from part 1.
\end{proof}

In particular, there are no such sequences starting at $a_0=1$, in any base
$b$. The corollary also shows that to find a sequence of this kind it suffices
to check the digit sum of $a_0$: if $\sigma_b(a_0)$ is not a power of $b$, no
later term can have digit sum a power of $b$.

However, a sequence can be infinite even when no term has digit sum a power of
$b$. We now introduce a different kind of infinite sequence, beginning with an
example.

\begin{exmp}
We work in base $6$ and note that $81\times16=1296=6^4$, so if we can find an $a_0$ that has digit sum $16$ and that $81a_0$ has digit sum $81$, then $a_2=16\times 81 \times a_0$ would simply be $a_0$ with $4$ zeroes appended and hence $\sigma_6(a_2)=\sigma_6(a_0)=16$. Then inductively, $a_{2k+1}=81\times a_{2k}$, $a_{2k+2}=16\times a_{2k+1}$.

This has the effect of the digit sum alternating between $16$ and $81$ indefinitely.

We now need to find such an $a_0$. So that:
\begin{itemize}
    \item $\sigma_6(a_0)=16$
    \item $\sigma_6(81a_0)=81$
\end{itemize}

To make this simpler we construct $a_0$ by using blocks of base 6 digits so that multiplying by $81$ avoids carrying into the next block.

Clearly one and two digit blocks are insufficient as $81=213_6$ requires three digits in base $6$.

So trying three digit blocks, we note that $81 \times 3=243=1043_6$, so in order to not require four digits (and hence carry into the next block), the blocks must be $001_6$ or $002_6$.

So now take $a_0=001,\ldots,001,002,\ldots,002_6$ to have $x$ blocks of $001_6$ and $y$ blocks of $002_6$. This needs have sum of digits in base $6$ of $16$. So $x+2y=16$.

Then $81a_0=213,\ldots,213,430,\ldots,430_6$. This needs to have sum of digits in base $6$ of $81$. So $6x+7y=81$.

We hence require a positive integer solution to the linear system:

$$x+2y=16$$
$$6x+7y=81$$

The solution is $x=10$, $y=3$ and:

$a_0=1,001,001,001,001,001,001,001,001,001,002,002,002_6=10,362,398,867,320,724,083,596,051,506$.

Note that there was no particular reason that the linear system needed integer solutions. Indeed, if we had pursued a similar example in base $6$ with $6^4=48\times27$ and sum of digits alternating between $48$ and $27$, then $a_0=001,\ldots,001,002,\ldots,002_6$ would have $48a_0=120,\ldots,120,240,\ldots,240_6$ and we would need positive integer solution to:

$$x+2y=27$$
$$3x+6y=48$$

This in fact has no solution at all.

Note that this is not the only way to produce $a_0$, nor does it guarantee the least. By running some code we found the least possible $a_0$ to be $119,037,716,653,231$.
\end{exmp}

For base 10, we would need two numbers $\alpha$ and $\beta$ such that $\alpha\beta$ is some power of $10$. This would mean each would be of the form $2^a5^b$ with $a\neq b $.

We note that once again $\sigma(a_0)=\alpha$ and $\sigma(\beta a_0)=\beta$ so that:

$$\beta a_0\equiv \sigma(\beta a_0)\equiv\beta\pmod{9}$$

and $\gcd(\beta,9)=1$ so that $a_0\equiv 1\text{ mod }9$ and so $\alpha=\sigma(a_0)\equiv 1 \text{ mod }9$.

So if $\alpha=2^a5^b$ for without loss of generality $a>b$ we have:

$$1\equiv2^a5^b=2^{a-b}10^b\equiv2^{a-b}\text{ mod }9$$

Thus, by inspection $a-b$ is a multiple of $6$.

Hence at least, $\alpha=2^6=64$ and $\beta=5^6=15625$.

We formalize these types of sequences by:

\begin{defn}\label{def:periodic}
A Harshad sequence $(a_n)$ in base $b$ is periodic if there are integers
$L\geq 1$ and $k\geq 1$ such that $a_{n+L}=b^ka_n$ for all $n\geq 0$. The least such $L$ is the period of the sequence.
\end{defn}

The periodic sequences with period $L=1$ are exactly the sequences of
Example 5.1 and Proposition~\ref{prop:ray}: if $a_{n+1}=b^ka_n$ for all $n$, then $\sigma_b(a_{n+1})=a_{n+1}/a_n=b^k$ for all $n$, so $a_n=a_0b^{kn}$ with
$\sigma_b(a_0)=b^k$.

We now investigate these periodic sequences further and state:

\begin{thm}\label{thm:period1}
    Let $(a_n)$ be a Harshad sequence in base $b$ with period $L$. Then for all $n$:
$$a_n\equiv\sigma_b(a_{n+1})\equiv1\text{ mod }b-1$$
\end{thm}

\begin{proof}
    Let $a_{n+L}=b^ka_n$. For any $n$, once again applying $a_{m+1}=\sigma_b(a_{m+1})a_m$
repeatedly gives
$$b^ka_n=a_{n+L}=\sigma_b(a_{n+L})\cdots\sigma_b(a_{n+1})\,a_n,$$

So that $$b^k=\sigma_b(a_{n+L})\cdots\sigma_b(a_{n+1})$$

$b^k\equiv 1 \pmod{b-1}$, so each factor
$\sigma_b(a_m)$ with $m\geq 1$ is invertible modulo $b-1$. By
Lemma~\ref{lem:modN}, $a_m\equiv\sigma_b(a_m)$, so $a_m$ is invertible modulo
$b-1$ for every $m\geq 1$.

Again by Lemma~\ref{lem:modN}, we have 
$a_{m+1}=\sigma_b(a_{m+1})a_m\equiv a_{m+1}a_m \pmod{b-1}$ for every $m\geq 0$.
Cancellation by the invertible $a_{m+1}$ gives $a_m\equiv 1 \pmod{b-1}$ for every
$m\geq 0$. Finally, $\sigma_b(a_{m+1})\equiv a_{m+1}\equiv 1 \pmod{b-1}$.

\end{proof}

\begin{thm}\label{thm:period2}
    Let $(a_n)$ be a Harshad sequence in base $b$ with period $L$ so that $a_{n+L}=b^ka_n$ for some positive integer $k$. Then for all $n$:
    \begin{enumerate}
      
        \item $\sigma_b(a_{n+1})\leq\sigma_b(a_n)\sigma_b(\sigma_b(a_{n+1}))$
        \item $\sigma_b(a_{n})\leq\sigma_b(a_{n+1})\sigma_b(\frac{b^k}{\sigma_b(a_{n+1})})$
    \end{enumerate}
\end{thm}

\begin{proof}
    Part i) follows from Lemma~\ref{lem:submult} and the fact that $a_{n+1}=a_n\sigma_b(a_{n+1})$.
    For part ii), first note that:

    $$a_{n+L}=\sigma_b(a_{n+L})\cdots\sigma_b(a_{n+1})a_n$$

    So that:

    $$b^k=\frac{a_{n+L}}{a_n}=\sigma_b(a_{n+L})\cdots\sigma_b(a_{n+1})$$

    So that $\sigma_b(a_{n+1})$ divides $b^k$ and $\frac{b^k}{\sigma_b(a_{n+1})}$ is integer.

    Hence:

    $$\sigma_b(a_n)=\sigma_b(b^ka_n)=\sigma_b(a_{n+1}\frac{b^k}{\sigma_b(a_{n+1})})\leq\sigma_b(a_{n+1})\sigma_b(\frac{b^k}{\sigma_b(a_{n+1})})$$

    again using Lemma~\ref{lem:submult}.
\end{proof}

\begin{cor}
    If $b$ is a prime power, then there are no periodic chains with $L\geq2$.
\end{cor}

\begin{proof}
    Write $b=p^e$ with $p$ prime, and let $a_{n+L}=b^ka_n$ for all $n$. As in the proof of Theorem~\ref{thm:period1},
$$b^k=\sigma_b(a_{n+L})\cdots\sigma_b(a_{n+1})$$
so each $\sigma_b(a_m)$ with $m\geq 1$ divides $b^k=p^{ek}$, and hence
$\sigma_b(a_m)=p^c$ for some $c\geq 1$ (note that$\sigma_b(a_m)\geq 2$). By
Theorem~\ref{thm:period1}, $p^c\equiv 1 \pmod{p^e-1}$.

Write $c=qe+t$ with $0\leq t<e$. Since $p^e\equiv 1 \pmod{p^e-1}$, we have
$p^c\equiv p^t \pmod{p^e-1}$. If $t\geq 1$, then $1<p^t<p^e-1$, so
$p^t\not\equiv 1 \pmod{p^e-1}$, and we have a contradiction. Hence $t=0$, and
$\sigma_b(a_m)=b^q$ with $q\geq 1$.

So all $a_m$ with $m\geq 1$ has digit sum a power of $b$ greater than
$1$. Let $\sigma_b(a_1)=b^j$. For any $m\geq 1$, Lemma~\ref{lem:rescale}
applied to $a_0,\ldots,a_m$ gives $\sigma_b(a_0)=\sigma_b(a_m)$, so every term
has digit sum $b^j$, and $a_m=a_0b^{jm}$ for all $m$. Thus
$a_{m+1}=b^ja_m$ for all $m$, and the period is $1$.
\end{proof}

\subsection{$L=2,b=10$}
    We continue our example with $L=2$ and $b=10$, where we found that at least $\alpha=64$ and $\beta=15625$. We now test $\alpha=64\times10^a$ and $\beta=15625$ to find a pair that works.

    We now apply Theorem~\ref{thm:period2} Part i). This tells us that $\sigma(a_{n+1})\leq\sigma(a_n)\sigma(\sigma(a_{n+1}))$ so for $\sigma(a_n)=\alpha$ and then $\sigma(a_{n+1})=\beta$ we have:
    $$\beta\leq\alpha\sigma({\beta})$$

    That is:

    $$15625\leq64\times 10^a\times19$$

    So $a\geq2$.

    Theorem~\ref{thm:period2} Part ii) tells us that: $\sigma(a_{n})\leq\sigma(a_{n+1})\sigma(\frac{10^k}{\sigma(a_{n+1})})$, so:

    $$64\times 10^a\leq15625\sigma(\frac{10^{6+a}}{15625})$$

    and so $a\leq3$.

    Hence $a=2,3$ could work. For $a=2$, the term $15625a_0$ has digit sum $15625$, so has at least $\lceil 15625/9 \rceil = 1737$ digits. It has at most $5 $ more digits than $a_0$, so $a_0$ must have at least $1732$ digits.

    We now give a full example:

    \begin{exmp}\label{ex:base10}
Let $w$ be the number whose base-$10$ digits are $460$ nines followed by $565$
fours, with five zeros between consecutive non-zero digits. Since
$15625\times 9=140625$ and $15625\times 4=62500$ have at most six digits, the
blocks of $15625w$ do not overlap, so
$\sigma(w)=460\cdot 9+565\cdot 4=6400$ and
$\sigma(15625w)=460\cdot 18+565\cdot 13=15625$. Hence
$w,\ 15625w,\ 10^8w,\ 15625\cdot 10^8w,\ \ldots$ is a periodic sequence with
$L=2$ and $k=8$. The number $w$ has $6145$ digits.
\end{exmp}

    \section{Table of results}

\begin{table}[!htbp]
\centering
\caption{The tree $T_b(1)$ for $2\leq b\leq 18$. Finite rows are complete: height is the length of the longest sequence, size counts all vertices including the root, and digits is the largest number of base-$b$ digits of a vertex at the deepest level. For open rows, no empty level was found after substantial computation time; height and size are what had been reached by then.}
\label{tab:bases}
\small
\begin{tabular}[t]{@{}rrlrrr@{}}
\toprule
$b$ & $b-1$ & $T_b(1)$ & height & size & digits\\
\midrule
2 & 1 & finite & 0 & 1 & 1\\
3 & 2 & finite & 74 & 604 & 289\\
4 & 3 & finite & 41 & 173 & 108\\
5 & 4 & finite & 15 & 73 & 28\\
6 & 5 & finite & 278 & 6592 & 998\\
7 & 6 & open & $\geq 502$ & $\geq 308076$ & \\
8 & 7 & finite & 32 & 286 & 64\\
9 & 8 & finite & 180 & 10575 & 518\\
10 & 9 & finite & 440 & 15095 & 1434\\
11 & 10 & open & $\geq 502$ & $\geq 312564$ & \\
12 & 11 & finite & 70 & 1398 & 154\\
13 & 12 & open & $\geq 502$ & $\geq 509070$ & \\
14 & 13 & finite & 34 & 376 & 64\\
15 & 14 & open & $\geq 502$ & $\geq 268088$ & \\
16 & 15 & open & $\geq 404$ & $\geq 13372866$ & \\
17 & 16 & open & $\geq 502$ & $\geq 103003$ & \\
18 & 17 & finite & 27 & 549 & 44\\
\bottomrule
\end{tabular}\hfill

\end{table}

\begin{table}[!htbp]
\centering
\caption{The tree $T_{10}(a_0)$ for $1\leq a_0\leq 40$: height and number of vertices (including the root). The symbol $\infty$ marks the periodic sequences with $L=1$ as seen in Example 5.1 and Proposition 5.6}
\label{tab:a0}
\small
\begin{tabular}[t]{@{}rrrr@{}}
\toprule
$a_0$ & mod 9 & height & size\\
\midrule
1 & 1 & 440 & 15095\\
2 & 2 & 20 & 30\\
3 & 3 & 4 & 6\\
4 & 4 & 12 & 48\\
5 & 5 & 7 & 8\\
6 & 6 & 2 & 3\\
7 & 7 & 439 & 14858\\
8 & 8 & 4 & 6\\
9 & 0 & 27 & 135\\
10 & 1 & 440 & 15095\\
\bottomrule
\end{tabular}\hfill
\begin{tabular}[t]{@{}rrrr@{}}
\toprule
$a_0$ & mod 9 & height & size\\
\midrule
11 & 2 & 20 & 41\\
12 & 3 & 4 & 6\\
13 & 4 & 5 & 17\\
14 & 5 & 17 & 34\\
15 & 6 & 6 & 7\\
16 & 7 & 8 & 33\\
17 & 8 & 4 & 5\\
18 & 0 & 19 & 29\\
19 & 1 & $\infty$ & $\infty$\\
20 & 2 & 20 & 30\\
\bottomrule
\end{tabular}\hfill
\begin{tabular}[t]{@{}rrrr@{}}
\toprule
$a_0$ & mod 9 & height & size\\
\midrule
21 & 3 & 58 & 491\\
22 & 4 & 12 & 39\\
23 & 5 & 4 & 6\\
24 & 6 & 1 & 2\\
25 & 7 & 17 & 59\\
26 & 8 & 92 & 1109\\
27 & 0 & 3 & 5\\
28 & 1 & $\infty$ & $\infty$\\
29 & 2 & 1 & 2\\
30 & 3 & 4 & 6\\
\bottomrule
\end{tabular}\hfill
\begin{tabular}[t]{@{}rrrr@{}}
\toprule
$a_0$ & mod 9 & height & size\\
\midrule
31 & 4 & 10 & 20\\
32 & 5 & 2 & 3\\
33 & 6 & 2 & 3\\
34 & 7 & 41 & 193\\
35 & 8 & 23 & 48\\
36 & 0 & 5 & 17\\
37 & 1 & $\infty$ & $\infty$\\
38 & 2 & 28 & 125\\
39 & 3 & 5 & 11\\
40 & 4 & 12 & 48\\
\bottomrule
\end{tabular}
\end{table}

\section{Conjecture and Heuristic Model}

\begin{conj}
    For any base $b$, every Harshad sequence with $a_0=1$ terminates.
\end{conj}

Our computations give some credibility to this claim, but for an arbitrary $b$ could be incredibly expensive to compute and still would not establish the result for all $b$. We instead offer a heuristic model to establish why we believe this to be true.

We let $b$ be arbitrary and consider a Harshad sequence $a_0\ldots,a_n$.

Now there exists a next term $a_{n+1}$ in the sequence if $\frac{a_{n+1}}{\sigma_b(a_{n+1})}=a_n$. That is, if there is a solution to $\sigma_b(a_nx)=x$. The important question is how many solutions $x$ are there to a typical $a_n$. This is equivalent to asking: what is the expected branching at any vertex of a given $T_b(1)$?

Since $\sigma_b(x)\equiv x \text{ mod }b-1$, we must have $x\equiv a_nx$ which yields $(a_n-1)x\equiv 0 \pmod{b-1}$ so $x$ is a multiple of $\frac{b-1}{\gcd(a_n-1,b-1)}$, this follows by Lemma~\ref{lem:modN}.

We now make our assumption that this conjecture rests on: that the digits of $a_{n}x$ will be random.

So if $a_{n}x$ has $d$ digits, then $\sigma_b(a_nx)$ is approximately normally distributed with mean $\frac{(b-1)d}{2}$ and variance $\frac{d(b^2-1)}{12}$. This follows from by the central limit theorem, and the corresponding local limit theorem. \cite{petrov1975sums} \cite{mauduit1997arithmetic}. 

We know that $\sigma_b(a_nx)\equiv x\text{ mod }b-1$, so only one out of every $b-1$ is a possible solution, therefore the probability of a solution is $(b-1)\varphi(x)$ for $\varphi$ the normal density probability function.

We then sum the probabilities, noting that the candidate solutions $X$ are spaced $g=\frac{b-1}{\gcd(a_n-1,b-1)}$ apart.

$$E(\text{number of solutions})\approx\sum_{x\in X}(b-1)\varphi(x)=(b-1)\sum_{x\in X}\varphi(x)\approx\frac{b-1}{g}\sum_{x\in\mathbb{N}}\varphi(x)\approx\frac{b-1}{g}=\gcd(a_n-1,b-1)$$

By Corollary~\ref{cor:idempotent}, the
terms of a sequence starting at $1$ eventually lie in a fixed residue class modulo
$b-1$. For terms divisible by $b-1$ we have $\gcd(a_n-1,b-1)=1$, so each such
vertex of the tree has on average one child. This is known as a critical branching process, and such a process dies out with probability $1$~\cite{athreya1972branching}. 

In the other classes $c$ with $c^2\equiv c$ (the only ones possible by Corollary~\ref{cor:idempotent}), a vertex has on average one child in its own class, with the remaining children in classes closer to $0$, so those pathways are also critical.

The model therefore predicts that $T_b(1)$ is finite, although possibly very large.

Note that more prime factors of $b-1$ means a bigger tree as each extra prime adds another layer of residue classes that must resolve to $0$, so the population grows larger before it can settle into the critical branching.

In order to test this heuristic model we ran a Monte Carlo test by sampling $T$ random $d$-digit integers in the residue class $c$ modulo $b-1$ (with non-zero last digit) and counted the solutions $x\geq 2$ of $\sigma_b(mx)=x$. The model
predicts a mean of $\gcd(c-1,b-1)$. The error is one standard error of the mean.

\begin{table}[!htbp]
\centering
\caption{Monte Carlo test of the heuristic model. }
\label{tab:montecarlo}
\begin{tabular}{@{}rrrrrl@{}}
\toprule
$b$ & class $c$ & digits $d$ & samples $T$ & predicted mean & measured mean \\
\midrule
7  & 0  & 40  & 100{,}000 & 1  & $1.018 \pm 0.003$ \\
7  & 0  & 160 & 10{,}000  & 1  & $1.002 \pm 0.010$ \\
10 & 0  & 20  & 200{,}000 & 1  & $1.046 \pm 0.002$ \\
10 & 0  & 40  & 100{,}000 & 1  & $1.022 \pm 0.003$ \\
10 & 0  & 80  & 40{,}000  & 1  & $1.012 \pm 0.005$ \\
10 & 0  & 160 & 10{,}000  & 1  & $1.004 \pm 0.010$ \\
17 & 0  & 40  & 100{,}000 & 1  & $1.005 \pm 0.003$ \\
17 & 0  & 160 & 10{,}000  & 1  & $1.003 \pm 0.010$ \\
31 & 0  & 40  & 1{,}500   & 1  & $1.006 \pm 0.024$ \\
\midrule
7  & 3  & 60  & 2{,}000   & 2  & $2.033 \pm 0.030$ \\
7  & 4  & 60  & 2{,}000   & 3  & $3.036 \pm 0.036$ \\
31 & 6  & 40  & 1{,}500   & 5  & $5.116 \pm 0.054$ \\
31 & 16 & 40  & 1{,}000   & 15 & $15.254 \pm 0.112$ \\
\bottomrule
\end{tabular}
\end{table}

\bibliographystyle{unsrt}
\bibliography{references}

\end{document}